\documentclass[a4paper, twoside, 12pt]{article}
\usepackage[english]{babel}
\usepackage{geometry}
\newgeometry{tmargin=2cm, bmargin=3cm, lmargin=3.15cm, rmargin=3.15cm}
\usepackage{color}
\usepackage{amssymb}
\usepackage[hyperfootnotes=false]{hyperref}
\usepackage{amsthm}
\usepackage{authblk}
\usepackage{amsmath}
\usepackage{amsfonts}
\usepackage{mathtools}
\usepackage{relsize}
\usepackage{mathrsfs}
\usepackage{titletoc}
\usepackage{titlesec}
\newtheorem{prop}{Proposition}[section]
\newtheorem{thm}[prop]{Theorem}
\newtheorem{lemma}[prop]{Lemma}
\newtheorem{cor}[prop]{Corollary}
\newtheorem{df}[prop]{Definition}

\theoremstyle{definition}
\newtheorem{ex}[prop]{Example}
\newtheorem{rmk}[prop]{Remark}

\usepackage{xpatch}
\makeatletter
\AtBeginDocument{\xpatchcmd{\@thm}{\thm@headpunct{.}}{\thm@headpunct{}}{}{}}
\makeatother

\title{\textbf{On discs contained in filled Julia sets}}
\author{Przemysław Sprus}
\date{} 

\begin{document}

\let\oldproofname=\proofname
\renewcommand{\proofname}{\rm\bf{\oldproofname}}

\vspace{-43pt}
{\let\newpage\relax\maketitle}

\maketitle

\vspace{-43pt}
\renewcommand{\thefootnote}{}



\renewcommand{\thefootnote}{\arabic{footnote}}
\setcounter{footnote}{0}

\begin{abstract}
We present some results concerning closed discs contained in the filled Julia sets associated with polynomials $f_c:\mathbb{C} \ni z \longmapsto z^{2}+c \in \mathbb{C}$ mostly for $c\in \left[-2,\frac{1}{4} \right]$ but also some other values. We investigate also a few non-autonomous Julia sets. As an application we prove that the pluricomplex Green function associated with the non-autonomous Julia set of the sequence $(f_{c_n})_{n=1}^{\infty}$ is H{\"o}lder continuous, provided $(c_n)_{n=1}^{\infty} \subset \overline{D}\left(0,\frac{1}{4} \right)$.
\end{abstract}

\begin{quote}
\small
\noindent\textit{Note.}
This version incorporates the published erratum
to the proof of Theorem~5.4 (Theorem \ref{mainthm} in the
present version) of the original paper
in \textit{Dolomites Research Notes on Approximation}
18 (2025), 27--40.
Several minor corrections have also been made.
\end{quote}

\section{Introduction}

Let $p$ be a polynomial. The associated \textit{filled Julia set} is defined by the formula
$$\mathcal{K}[p]:=\{z \in \mathbb{C}: \ (p^{\circ n}(z))_{n=1}^{\infty} \ \mathrm{is \ bounded} \},$$ where we use the notation $p^{\circ n}$ to
denote the composition $p \circ \ldots \circ p$ of $n$ copies of $p$. \textit{The Julia set} of $p$ is $\mathcal{J}[p]=\partial \mathcal{K}[p]$. If $\deg{p} \geq 2$, then $\mathcal{J}[p]$ and $\mathcal{K}[p]$ are non-empty, compact, perfect sets. Moreover they are completely invariant under the action of $p$, i.e.
$$p^{-1}(\mathcal{K}[p])=\mathcal{K}[p]=p(\mathcal{K}[p]), \qquad p^{-1}(\mathcal{J}[p])=\mathcal{J}[p]=p(\mathcal{J}[p]).$$ For the background we refer the reader e.g. to \cite{K. Falconer1} or \cite{CG}.\\

We will use the following equivalent characterisation of a Julia set in terms of the derivative of the associated polynomial.

\begin{thm}\textup{\cite[Theorem 14.10]{K. Falconer1}}
\label{ch1}
Let $p$ be a polynomial with $\deg{p} \geq 2$. Then
$$\mathcal{J}[p]=\overline{ \{z \in \mathbb{C}| \ \exists k \geq 0:\ p^{\circ k}(z)=z \ \wedge \ |(p^{\circ k})'(z)|>1 \}}.$$
\end{thm}
\noindent
Recall another fact.

\begin{thm}\textup{\cite[Theorem III.1.1]{CG}}
\label{ch2}
Let $p$ be a polynomial with $\deg{p} \geq 2$. Then
$$ \big \{z \in \mathbb{C}| \ \exists \theta \in \mathbb{Q}:\ p(z)=z \ \wedge \ p'(z)=e^{2\pi i \theta} \big \} \subset \mathcal{J}[p].$$
\end{thm}

In what follows $\overline{D}(a,r):=\{z\in\mathbb{C} : |z-a| \leq r \}$ is the closed disc in the complex plane with center $a\in \mathbb{C}$ and radius $r>0$. We will consider the family of polynomials $f_c:\mathbb{C} \ni z \longmapsto z^{2}+c \in \mathbb{C}$ for $c\in \mathbb{C}$. We are primarily interested in the case $c\in\left[-2,\frac{1}{4} \right]$. Recall that this interval is the intersection of the Mandelbrot set with the real axis. It follows that the sets $\mathcal{K}[f_c]$ for such $c$ are connected. Recall that $\mathcal{K}[f_c]$ is also connected for $c \in \overline{D}\left(0,\frac{1}{4} \right)$.

The starting points for our investigations were some results from \cite{A. F. Beardon} and \cite{D. Dumitru}. The authors of \cite{A. F. Beardon} proved that $r_c:=\frac{1}{2}+\sqrt{\frac{1}{4}-c}$ is the smallest radius of a closed disc containing $\mathcal{K}[f_c]$ for every $c\in (-\infty,0]$. We are interested in the largest radii of some discs contained in the filled Julia set of $f_c$.

As a nice application of some of our results we prove the H{\"o}lder continuity of the Green function of some non-autonomous Julia sets.

\section{Discs and ellipses with center 0}

In this section we establish a few results concerning closed discs with center 0 contained in some filled Julia sets. Recall first the following fact.

\begin{prop}\textup{\cite[Proposition 2.1]{D. Dumitru}}
\label{D0}
$\overline{D}\left(0,\frac{1}{2}\right) \subset \mathcal{K}[f_c]$ for every $c\in \left[-\frac{1}{4},\frac{1}{4}\right]$.
\end{prop}

Let us look at some illustrations.

\begin{ex}
The filled Julia sets associated with $f_c$ for some chosen $c$ and the corresponding discs are shown in the images below.
\begin{center}
{\includegraphics[width=0.9\textwidth]{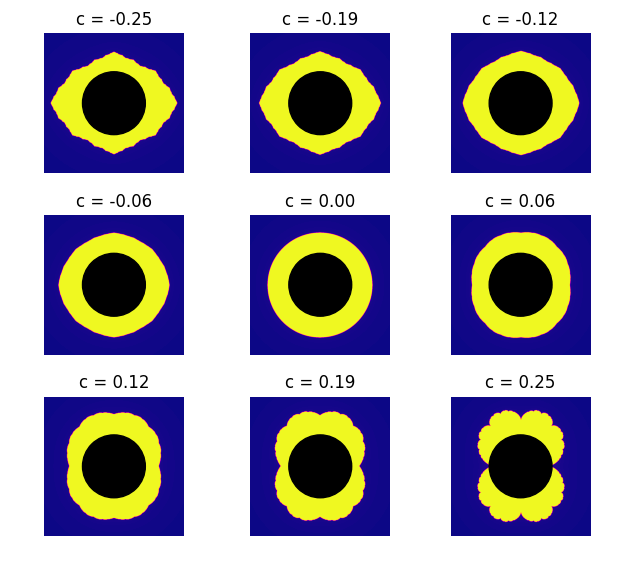}}
\end{center}
\end{ex}

We would like to find a radius larger than $\frac{1}{2}$. Define $\rho_c:=\frac{1}{2}+\sqrt{\frac{1}{4 }-c}$. We see that $\rho_c \in \left[\frac{1}{2},1 \right]$ if  $c \in \left[0,\frac{1}{4} \right]$.

\begin{lemma}
\label{rho}
$$\forall c\in \left(-\infty,\frac{1}{4} \right]:\quad \rho_{c} \in \mathcal{J}[f_c].$$
\end{lemma}

\begin{proof}
Note that $\rho_c$ is a fixed point of $f_c$.

Fix first $c \in \left(-\infty,\frac{1}{4}\right)$. We obtain
$$|f_c'(\rho_c)|=|2\rho_c|=1+2\sqrt{\frac{1}{4}-c}>1,$$ since $c \in \left(-\infty,\frac{1}{4}\right)$. Therefore Theorem \ref{ch1} yields $\rho_c\in \mathcal{J}[f_c]$.

Moreover, if $c=\frac{1}{4}$, then $f'_{\frac{1}{4}}(\rho_{\frac{1}{4}})=2\rho_{\frac{1}{4}}=1=e^{2\pi i\cdot 0}$, hence $\rho_{\frac{1}{4}} \in \mathcal{J}[f_{\frac{1}{4}}]$ by Theorem \ref{ch2}.
\end{proof}

Let $\mathcal{E}$ denote the family of ellipses with semi-axes contained in the axes of the coordinate system in $\mathbb{C}$. For an ellipse $E \in \mathcal{E}$ let $\mathsf{O}(E)$ denote the bounded connected component of $\mathbb{C} \setminus E$. We want to recall and use a result given in \cite{A. F. Beardon}. Since the authors did not prove it, we include here a proof for the convenience of the reader.

\begin{prop}\textup{\cite[Remark 1]{A. F. Beardon}}
\label{rmkb}
For $c\in \left[0,\frac{1}{4} \right]$ we have
$$E_c:=\bigg \{z\in \mathbb{C}: \ \frac{(\mathrm{Re}(z))^2}{\rho_c^2}+\frac{( \mathrm{Im}(z))^2}{\rho_c+c}=1 \bigg \} \subset \mathcal{K}[f_c].$$
In addition
$$E_c=\bigcup \{E \in \mathcal{E}:\ \overline{\mathsf{O}(E)} \subset \mathcal{K}[f_c] \}.$$
\end{prop}

\begin{proof}
Fix $c \in \left[0,\frac{1}{4} \right]$. Recall that $\rho_c$ is a fixed point of $f_c$, thus
\begin{equation}
\label{eq1}
\rho_{c}^2+c=\rho_c,
\end{equation}
and therefore
\begin{equation*}
\label{rcpc}
\rho_c+c=2\rho_c-\rho_c^2=\rho_c(2-\rho_c)>0.
\end{equation*}
In particular $E_c$ is indeed an ellipse. 
 We consider its parametrisation
$$\Gamma_{E_c}:[0,2\pi) \ni t \longmapsto (\rho_c\cos{t},\sqrt{\rho_c+c}\sin{t}) \in \mathbb{R}^2 .$$
Fix $z_0 \in E_c$. We have $z_0=\rho_c\cos{\theta}+i\sqrt{\rho_c+c}\sin{\theta}$
for some $\theta \in [0,2\pi)$, hence by the definition of $f_c$ and (\ref{eq1}) we obtain
\begin{align*}
f_c(z_0)&=\rho_c^2\cos^2{\theta}-(\rho_c+c)\sin^2{\theta}+c+i\rho_c\sqrt{\rho_c+c}\sin{2\theta}\\
&=\rho_c\cos{2\theta}+i\rho_c\sqrt{\rho_c+c}\sin{2\theta}.
\end{align*}
Therefore
$$f_c(z_0)\in E_c':=\bigg \{z\in \mathbb{C}: \ \frac{(\mathrm{Re}(z))^2}{\rho_c^2}+\frac {(\mathrm{Im}(z))^2}{\rho_c^2(\rho_c+c)}=1 \bigg \}.$$

We have proved that $f_c(E_c) \subset E_c'$. Similarly, we show that $E_c' \subset f_c(E_c)$. Hence $f_c(E_c)=E_c'$.\\

Since $f_c$ is holomorphic, it is an open mapping, thus
$$\partial f_c(\mathsf{O}(E_c))\subset f_c(\partial (\mathsf{O}(E_c)))=f_c(E_c)=E_c'.$$
In addition, $\mathsf{O}(E_c')\subset \mathsf{O}(E_c)$, since $\rho_c \leq 1$.
Hence $f_c(\mathsf{O}(E_c))\subset \mathsf{O}(E_c)$. Therefore $f^{\circ n}_c(\mathsf{O}(E_c)) \subset \mathsf{O}(E_c)$ for every integer $n\geq 1$, which means that $\mathsf{O}(E_c) \subset \mathcal{K}[f_c]$.\\

In view of Lemma \ref{rho}, we know that $\rho_c \in \mathcal{J}[f_c]$, hence by the invariance of the Julia set and the definition of $f_c$ we obtain
$$\{\rho_c,-\rho_c \}=f_c^{-1}(\rho_c) \subset \mathcal{J}[f_c],$$
and also
$$\{i\sqrt{\rho_c+c},-i\sqrt{\rho_c+c}\}=f_c^{-1}(-\rho_c) \subset \mathcal{J}[f_c].$$
Moreover $\{\rho_c, -\rho_c, i\sqrt{\rho_c+c}, -i\sqrt{\rho_c+c} \} \subset E_c$, so the proof is completed.
\end{proof}

Now we are able to prove that the radius in Proposition \ref{D0} can be enlarged.

\begin{prop}
\label{optim}
Fix $c\in \left[0,\frac{1}{4} \right]$. Then
$\overline{D}(0,\rho_c)\subset \mathcal{K}[f_c]$. Moreover
$$\rho_c=\max \bigg \{r>0:\ \overline{D}\left(0,r \right) \subset \mathcal{K}[f_c] \bigg \}.$$
\end{prop}

\begin{proof}
Fix $c \in \left[0,\frac{1}{4} \right]$. In view of Proposition \ref{rmkb} it is sufficient to show that $\overline{D}(0,\rho_{c}) \subset \overline{\mathsf{O}(E_c)}$. By (\ref{eq1}) we have $\rho_{c}^2=\rho_c-c\leq \rho_c+c$. Therefore for any $z\in \overline{D}(0,\rho_c)$
$$\frac{(\mathrm{Re}(z))^2}{\rho_c^2}+\frac{( \mathrm{Im}(z))^2}{\rho_c+c}\leq  \frac{(\mathrm{Re}(z))^2}{\rho_c^2}+\frac{( \mathrm{Im}(z))^2}{\rho_c^2} \leq 1.$$

The additional assertion follows from Lemma \ref{rho}.
\end{proof}

We can generalise the previous result.

\begin{prop}
\label{myres}
$\overline{D}(0,\rho_{|c|}) \subset \mathcal{K}[f_c]$ for every $c\in \left[-\frac{1}{4},\frac{1}{4} \right]$.
\end{prop}

\begin{proof}
Fix $c\in \left[-\frac{1}{4},\frac{1}{4} \right]$ and $z_0 \in \overline{D}(0,\rho_{|c|})$. Then
$z_0=r\cos{t}+ir\sin{t}$
for some $r\in [0,\rho_{|c|}]$ and $t\in [0,2\pi)$. Thus
$$f_c(z_0)=r^2\cos^2{t}+2ir^2\sin{t}\cos{t}-r^2\sin^2{t}+c=r^2\cos{2t}+c+ir^2\sin{2t},$$
so $f_c(z_0)\in \overline{D}(c,\rho_{|c|}^2)$, since $r^2\in [0,\rho_{|c|}^2]$. 

Hence $f_c \left(\overline{D}(0,\rho_{|c|})\right)\subset \overline{D}(c,\rho_{|c|}^2)$. Moreover, $\overline{D}(c,\rho_{|c|}^2)\subset \overline{D}(0,\rho_{|c|})$, because $|c|=\rho_{|c|}-\rho_{|c|}^2$ by (\ref{eq1}).
We conclude that $f_c \left(\overline{D}(0,\rho_{|c|}) \right)\subset \overline{D}(0,\rho_{|c|})$. Consequently $f_c^{\circ n} \left(\overline{D}(0,\rho_{|c|})\right)\subset \overline{D}(0,\rho_{|c|})$ for all integers $n\geq 1$, which completes the proof.
\end{proof}

\begin{rmk}
Note that for $c\in \left[0,\frac{1}{4} \right]$ we get $\{\rho_{c},-\rho_{c}\} \subset \overline{D}(0,\rho_{c}) \cap \mathcal{J}[f_c]$ by Lemma \ref{rho}, Proposition \ref{optim} and the symmetry of $\mathcal{J}[f_c]$ with respect to the origin.
\end{rmk}

Let us look at some illustrations.

\begin{ex}
The filled Julia sets $\mathcal{K}[f_c]$ for some chosen $c$ and the corresponding discs are shown in the images below.
\begin{center}
{\includegraphics[width=0.9\textwidth]{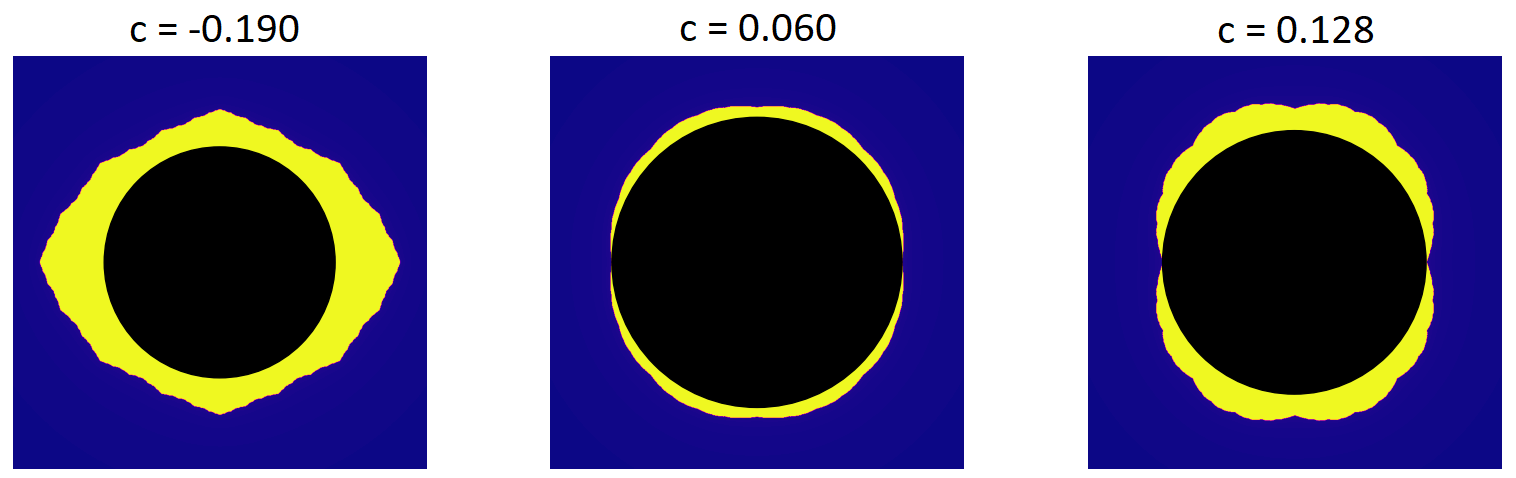}}
\end{center}
\end{ex}

As a consequence we obtain a generalisation of Proposition \ref{rmkb}.

\begin{cor}
$$\widetilde{E_c}:=\bigg \{z\in \mathbb{C}: \ \frac{(\mathrm{Re}(z))^2}{\rho_{|c|}^2}+\frac{( \mathrm{Im}(z))^2}{\rho_{|c|}+c}=1 \bigg \} \subset \mathcal{K}[f_c]$$
for $c\in \left[-\frac{1}{4},\frac{1}{4} \right]$.
\end{cor}

\begin{proof}
In view of Proposition \ref{rmkb} it is sufficient to consider $c \in \left[-\frac{1}{4},0\right]$. It follows from (\ref{eq1}) that $\rho_{|c|}^2=\rho_{|c|}-|c|=\rho_{|c|}+c$, so $\widetilde{E_c}=\partial \overline{D}(0,\rho_{|c|})$. Proposition \ref{myres} yields $\overline{D}(0,\rho_{|c|}) \subset \mathcal{K}[f_c]$.
\end{proof}

Now we prove the following generalisation of Proposition \ref{D0}.

\begin{prop}
\label{general}
$\overline{D}\left(0,\frac{1}{2} \right) \subset \mathcal{K}[f_c]$ for every $c\in \overline{D}\left(0,\frac{1}{4} \right)$.
\end{prop}

\begin{proof} (cf. Proof of \cite[Proposition 2.1]{D. Dumitru}) Fix $z \in \overline{D}\left(0,\frac{1}{2} \right)$. Note that
$$|f_{c}(z)|=|z^2+c|\leq |z|^2+|c|\leq \left(\frac{1}{2} \right)^2+\frac{1}{4}=\frac{1}{2}.$$
Inductively we can prove that 
$|f_{c}^{\circ n}(z)|\leq \frac{1}{2}$ for all integers $n\geq 1$.
\end{proof}

Let us now recall a special example from \cite{D. Dumitru}.

\begin{ex}\textup{\cite[Proposition 2.2]{D. Dumitru}}
\label{ex1}
\begin{enumerate}
\item{$\overline{D}(0,R_1) \subset \mathcal{K}[f_{-1}]$, where $R_1 \in \left(0,\frac{1}{2} \right)$ is such that $R_1^3+2R_1=1$.}
\item{$\overline{D}(-1,R_2) \subset \mathcal{K}[f_{-1}]$, where $R_2 \in \left(0,\frac{1}{2} \right)$ is such that $R_2^3+4R_2^2+4R_2=1$.}
\end{enumerate}
\end{ex}

The proof of these inclusions is based on the fact that the absolute term of $f_{-1}^{\circ 2}$ equals zero. One can apply a similar method to some other cases. Consider for instance
$$f^{\circ 3}_{c}(z)=z^8+4cz^6+(6c^2+2c)z^4+(4c^3+4c^2)z^2+c^4+2c^3+c^2+c$$
for some $c\in \mathbb{C}$. Solving the equation $c^4+2c^3+c^2+c=0$ we get polynomials $f_c$ for which the absolute term of $f_{c}^{\circ 3}$ equals to zero. As a consequence, repeating similar reasoning as in the proof of \cite[Proposition 2.2]{D. Dumitru}, we obtain the following result

\begin{ex}
\begin{enumerate}
\item{$\overline{D}(0,R_3) \subset \mathcal{K}[f_c]$, where $$c=\frac{1}{3}\left(-2-\sqrt[3]{\frac{2}{25-3\sqrt{69}}}-\sqrt[3]{\frac{1}{2}\left(25-3\sqrt{69} \right)} \right) \approx -1.75 $$ and $R_3\in \left(0,\frac{1}{5}\right)$ is such that
$R_3^7+4|c|R_3^5+|6c^2+2c|R_3^3+|4c^3+4c^2|R_3=1$.}
\item{$\overline{D}(0,R_4) \subset \mathcal{K}[f_c]$, where $c$ is one of the solutions of $c^4+2c^3+c^2+c=0$ (we take $c\approx -0.12256-0.74486i$) and $R_4\in \left(0.3,0.4\right)$ is such that
$R_4^7+4|c|R_4^5+|6c^2+2c|R_4^3+|4c^3+4c^2|R_4=1$.}
\end{enumerate}
\end{ex}

\begin{proof} 1.
It can be shown that $$f_c^{\circ 3}(z)=z^8+4cz^6+(6c^2+2c)z^4+(4c^3+4c^2)z^2.$$
We remark, by studying the sign of the polynomial $$P(x)=x^7+4|c|x^5+|6c^2+2c|x^3+|4c^3+4c^2|x-1$$ on the interval $\left[0,\frac{1}{5} \right]$, that there exists a unique $R_3 \in \left(0,\frac{1}{5} \right)$ such that $P(R_3)=0$. In particular $R_3^7+4|c|R_3^5+|6c^2+2c|R_3^3+|4c^3+4c^2|R_3=1$.

Let now $|z|\leq R_3$. Then
$$|f_c^{\circ 3}(z)|\leq |z|(|z|^7+4|c||z|^5+|6c^2+2c||z|^3+|4c^3+4c^2||z|)\leq R_3.$$
Thus inductively $|f_c^{\circ 3k}(z)|\leq R_3$ for every $k\geq 1$ and this implies $f_c^{\circ 3k}(z) \nrightarrow \infty$. Hence $\overline{D}(0,R_3) \subset \mathcal{K}[f_c]$.\\

The proof of 2. is analogous: $R_3$ needs to be replaced by $R_4$ respectively.
\end{proof}

Let us look at some illustrations.

\begin{ex}
The filled Julia sets $\mathcal{K}[f_c]$ for some chosen $c$ and the corresponding discs are shown in the images below.

\begin{center}    
{\includegraphics[width=0.6\textwidth]{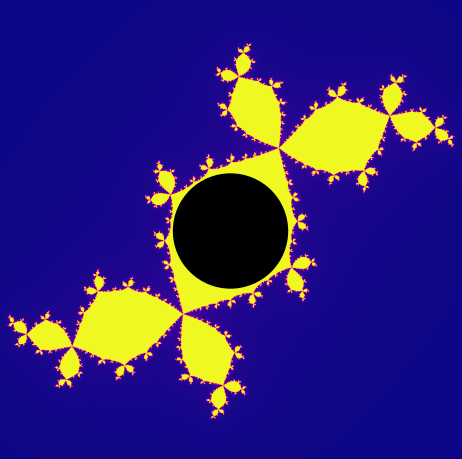}}

\footnotesize{$\mathcal{K}[f_c]$ for $c=-0.12-0.74i$ (in yellow) and $\overline{D}(0,R_4)$ (in black).}
\end{center}

\begin{center}
{\includegraphics[width=0.9\textwidth]{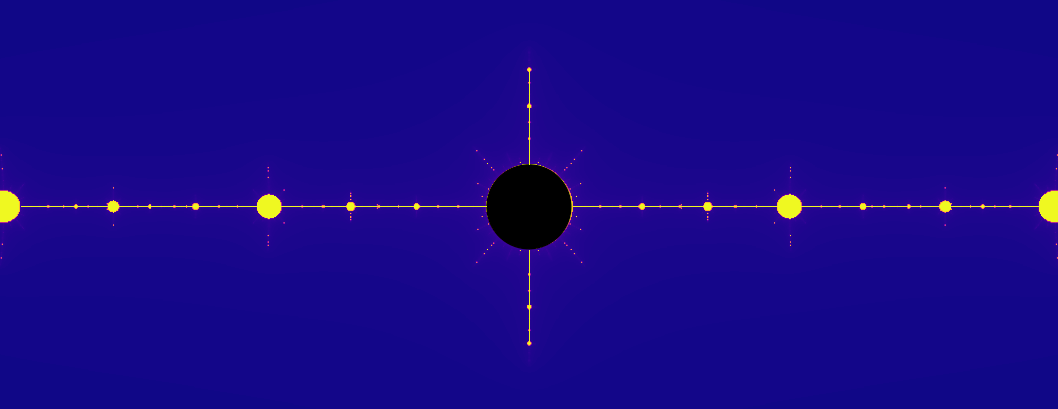}}

\footnotesize{$\mathcal{K}[f_c]$ for $c\approx -1.75$ (in yellow) and $\overline{D}(0,R_3)$ (in black).}
\end{center}
\end{ex}

\section{Discs with other centers}

Note first that $\rho_{c}-\sqrt{c}>0$ for $c \in \left(0,\frac{1}{4} \right)$. Now we prove the following

\begin{prop} Fix $c \in \left(0,\frac{1}{4} \right)$ and $z_0 \in \{\sqrt{-c},-\sqrt{-c} \}$. Then
$$\rho_{c}-\sqrt{c}\leq \max \bigg \{r>0:\ \overline{D}(z_0,r)\subset \mathcal{K}[f_c] \bigg \} \leq \frac{\rho_{c}}{\sqrt{c}}.$$
\end{prop}
\begin{proof}
We prove the first inequality. It is elementary to see that $\overline{D}(z_0,\rho_c-\sqrt{c})\subset \overline{D}(0,\rho_c)$. In addition, Proposition \ref{myres} implies that $\overline{D}(0,\rho_c) \subset \mathcal{K}[f_c]$. Therefore we obtain $\overline{D}(z_0,\rho_{c}-\sqrt{c}) \subset \mathcal{K}[f_c]$, which yields the claim.\\

Now we prove the second inequality. In view of Proposition \ref{myres} we know that $0 \in \mathcal{K}[f_c]$, hence by the invariance of the filled Julia set and the definition of $f_c$ we obtain
$$\{\sqrt{-c},-\sqrt{-c}\} \subset \mathcal{K}[f_c].$$
Hence $z_0 \in \mathcal{K}[f_c]$. Let $r_0=\max \bigg \{r>0:\ \overline{D}(z_0,r)\subset \mathcal{K}[f_c] \bigg \}$. \\

Next, we prove the inclusion $\overline{D}(0,|z_0|r_0) \subset f_c\left(\overline{D}(z_0,r_0)\right)$ following some ideas from \cite{T. Tao}. Let $w \in \overline{D}(0,|z_0|r_0)$. Since $f_c(z_0)=0$, the case $w=0$ is trivial. Assume now that $w\neq 0$. Then
$$\left|z_0+\sqrt{w-c} \right|\left|z_0-\sqrt{w-c} \right|=|f_c(z_0)-w|=|w|\leq |z_0|r_0,$$
so by the triangle inequality
$$\bigg | \frac{1}{z_0+\sqrt{w-c}} \bigg |+\bigg | \frac{1}{z_0-\sqrt{w-c}} \bigg |\geq \bigg | \frac{2z_0}{(z_0+\sqrt{w-c})(z_0-\sqrt{w-c})} \bigg |\geq \frac{2}{r_0}.$$
Hence
$$\bigg | \frac{1}{z_0-\sqrt{w-c}} \bigg |\geq \frac{1}{r_0} \qquad \text{or} \qquad \bigg | \frac{1}{z_0+\sqrt{w-c}} \bigg |\geq \frac{1}{r_0}.$$
Without loss of generality we assume that the first inequality holds. Then $\sqrt{w-c} \in \overline{D}(z_0,r_0)$, which implies that $w=f_c\left(\sqrt{w-c} \right)\in f_c\left(\overline{D}(z_0,r_0)\right)$ and the claim follows.\\

Moreover, $f_c\left(\overline{D}(z_0,r_0)\right)\subset \mathcal{K}[f_c]$ by the invariance of the Julia set. We conclude that $\overline{D}(0,|z_0|r_0) \subset \mathcal{K}[f_c]$. Consequently $|z_0|r_0\leq \rho_c$ by Proposition \ref{optim}.
\end{proof}

We note here that using Koebe's one-quarter theorem it can be shown that if $c\in \left(0,\frac{1}{4} \right]$ and $z_0 \in \{-\sqrt{-c},\sqrt{-c}\}$, then
$$\max \bigg \{r \in (0,\sqrt{c}]:\ \overline{D}(z_0,r)\subset \mathcal{K}[f_c] \bigg \} \leq \frac{2\rho_{c}}{\sqrt{c}}.$$
However our result is stronger. Let us further remark that for the given parameter range the centers $-\sqrt{-c}$ and $\sqrt{-c}$ lie on the imaginary axis.\\

Note that $z(c):=\frac{1-\sqrt{1-4c}}{2}$ is a fixed point of $f_c$. Recall now the following result.

\begin{prop}\textup{\cite[Proposition 2.1]{D. Dumitru}}
\label{D1}
$\overline{D}\left(\frac{1-\sqrt{1-4c}}{2},\sqrt{1-4c} \right) \subset \mathcal{K}[f_c]$ for every $c\in \left(0,\frac{1}{4} \right)$.
\end{prop}

Let us look at the boundary values of the interval in Proposition \ref{D1}. In this section we expand the definition of the closed disc to the case of $r=0$, putting $\overline{D}(a,0):=\{a\}$.

\begin{rmk}
\label{rmkbb}
Note that for $c=0$ we get $\overline{D}(0,1)= \mathcal{K}[f_0]$ and for $c=\frac{1}{4}$ we can write $\overline{D}\left(\frac{1}{2},0 \right)=\{\frac{1}{2}\} \subset \mathcal{K}[f_{\frac{1}{4}}]$, since $\frac{1}{2}$ is a fixed point of $f_{\frac{1}{4}}$.
\end{rmk}

Let us look at some illustrations.

\begin{ex}
The filled Julia sets $\mathcal{K}[f_c]$ for some chosen $c$ and the corresponding discs are shown in the images below.
\begin{center}
{\includegraphics[width=0.9\textwidth]{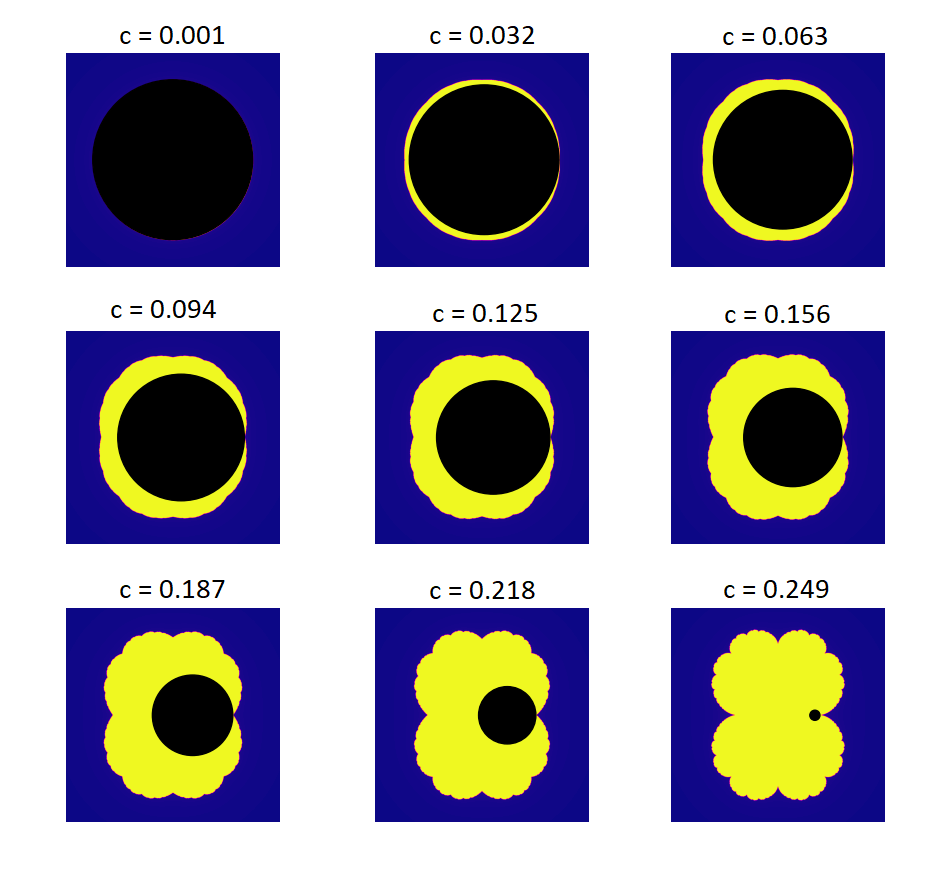}}
\end{center}
\end{ex}

The illustrations allow to suspect that the following result is true.

\begin{prop}
For every $c \in \left[0,\frac{1}{4}\right]$ we have
$$\max \bigg \{r\geq 0:\ \overline{D}\left(\frac{1-\sqrt{1-4c}}{2},r \right) \subset \mathcal{K}[f_c] \bigg \}=\sqrt{1-4c}.$$
\end{prop}
\begin{proof}
Fix $c \in \left[0,\frac{1}{4}\right]$. By Lemma \ref{rho} we have $\rho_{c}=\frac{1}{2}+\sqrt{\frac{1}{4}-c} \in \mathcal{J}[f_c]=\partial \mathcal{K}[f_c]$. But $\rho_{c} \in \partial \overline{D}\left(\frac{1-\sqrt{1-4c}}{2},\sqrt{1-4c} \right)$. Proposition \ref{D1} together with Remark \ref{rmkbb} completes the proof.
\end{proof}

Recall now another fact from \cite{{D. Dumitru}}.

\begin{prop}\textup{\cite[Proposition 2.1]{D. Dumitru}}
\label{D2}
$\overline{D}\left(\frac{1-\sqrt{1-4c}}{2},2-\sqrt{1-4c} \right)\subset \mathcal{K}[f_c]$ for every $c\in \left(-\frac{3}{4},0 \right)$.
\end{prop}

Once again let us look at the boundary points of the interval from the Proposition \ref{D2}.

\begin{rmk}
\label{rmkbbb}
Once again for $c=0$ we get $\overline{D}(0,1)= \mathcal{K}[f_0]$ and for $c=-\frac{3}{4}$ we can write $\overline{D}\left(-\frac{1}{2},0 \right)=\{-\frac{1}{2}\} \subset \mathcal{K}[f_{-\frac{3}{4}}]$, since $-\frac{1}{2}$ is a fixed point of $f_{-\frac{3}{4}}$.
\end{rmk}

Let us look at some illustrations.

\begin{ex}
The filled Julia sets $\mathcal{K}[f_c]$ for some chosen $c$ and the corresponding discs are shown in the images below.
\begin{center}
{\includegraphics[width=0.88\textwidth]{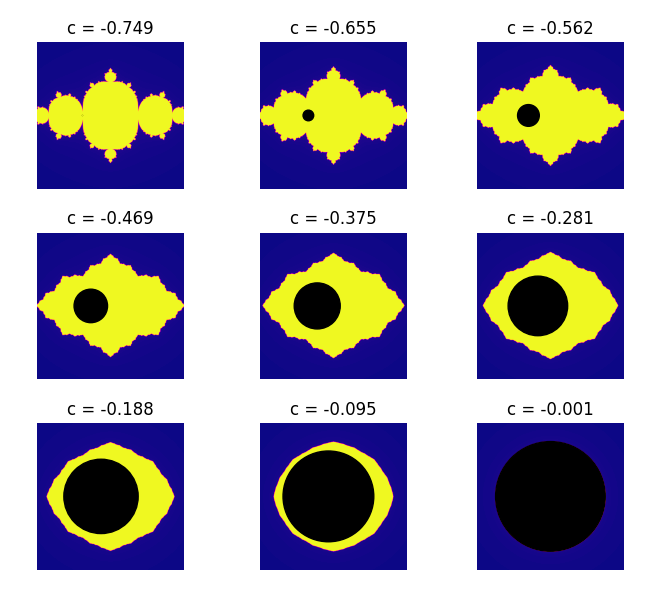}}
\end{center}
\end{ex}

\begin{lemma}
\label{gen}
For every $c \in \left[-2,-\frac{3}{4}\right]$ we have
$\frac{1-\sqrt{1-4c}}{2} \in \mathcal{J}[f_c]$.
\end{lemma}
\begin{proof}
Fix first $c \in \left[-2,-\frac{3}{4}\right)$. Recall that $z(c):=\frac{1-\sqrt{1-4c}}{2}$ is a fixed point of $f_c$. And since $c \in \left[-2,-\frac{3}{4}\right)$, we obtain
$$|f_c'(z(c))|=|2z(c)|=\sqrt{1-4c}-1>1.$$
Hence $z(c) \in \mathcal{J}[f_c]$ by Theorem \ref{ch1}.

Moreover
$\mathlarger{f_{-\frac{3}{4}}' \left(z\left(-\frac{3}{4} \right) \right)=-1=e^{2\pi i \cdot \frac{1}{2}}}$ and $z\left(-\frac{3}{4} \right)$ is a fixed point of $f_{-\frac{3}{4}}$,
so $z\left(-\frac{3}{4} \right)\in \mathcal{J}[f_{-\frac{3}{4}}]$ by Theorem \ref{ch2}.
\end{proof}
Lemma \ref{gen} shows that Proposition \ref{D2} can not be generalised for $c \in \left[-2,-\frac{3}{4}\right]$.

Let us finally observe the following corollary.

\begin{cor}
\begin{enumerate}
\item{$\overline{D}\left(\frac{\sqrt{1-4c}-1}{2},\sqrt{1-4c} \right) \subset \mathcal{K}[f_c]$ for every $c\in \left[0,\frac{1}{4} \right]$.}
\item{$\overline{D}\left(\frac{\sqrt{1-4c}-1}{2},2-\sqrt{1-4c} \right) \subset \mathcal{K}[f_c]$ for every $c\in \left[-\frac{3}{4},0 \right]$.}
\end{enumerate}
\end{cor}

\begin{proof}
It follows from Propositions \ref{D1} and \ref{D2}, Remarks \ref{rmkbb} and \ref{rmkbbb} and the symmetry of $\mathcal{K}[f_c]$ with respect to the origin.
\end{proof}

\section{Examples of non-autonomous Julia sets}

The notion of the filled Julia set can be generalised. Consider an arbitrary sequence of polynomials $(p_n)_{n=1}^{\infty}$ of degree at least two. The associated \textit{non-autonomous filled Julia set} of that sequence is defined by
$$\mathcal{K}[(p_n)_{n=1}^{\infty}]:=\{z \in \mathbb{C}:\ \left((p_n \circ \ldots \circ p_1)(z) \right)_{n=1}^{\infty} \ \mathrm{is \ bounded} \}.$$

\begin{rmk}
\label{fJs}
Note that it follows from the previous definition that
$$\mathcal{K}[(p_n)_{n=1}^{\infty}]=\bigcup_{r \in \mathbb{N}} \bigcap_{n \geq 1} (p_n \circ \ldots \circ p_1)^{-1}\left(\overline{D}(0,r)\right).$$
\end{rmk}

The \textit{non-autonomous Julia set} of a sequence $(p_n)_{n=1}^{\infty}$ is defined by $\mathcal{J}[(p_n)_{n=1}^{\infty}]:=\partial \mathcal{K}[(p_n)_{n=1}^{\infty}]$. The complement of the non-autonomous Julia set to the Riemann sphere $\mathbb{C}_{\infty}$, denoted by $\mathcal{F}[(p_n)_{n=1}^{\infty}]$, is called the \textit{Fatou set}, in accordance with the classical iteration theory. Connected components of the Fatou set are called \textit{stable domains}. If $\infty$ belongs to the Fatou set, we denote the corresponding stable domain by $A(\infty)$. A domain $M\subset \mathbb{C}_{\infty}$ is called \textit{invariant}, if $p_{n}(M)\subset M$ for all $n \in \mathbb{N}$. For some further information see e.g. \cite{BB03}, \cite{Buger} and \cite{KK18}. The author of \cite{B97} has shown that non-autonomous Julia sets can be finite, unlike the filled Julia set of one polynomial.

\begin{ex}\textup{\cite{B97}}
$\mathcal{K}[(z \longmapsto n^{2^n}z^2)_{n=1}^{\infty}]=\{0\}.$
\end{ex}

We will show below that some non-autonomous filled Julia sets contain some discs, which means that they are infinite.

\begin{prop}
\label{disconehalf}
Fix a sequence $(c_n)_{n=1}^{\infty} \subset \overline{D}\left(0,\frac{1}{4} \right)$. Then
$\overline{D}\left(0,\frac{1}{2} \right) \subset \mathcal{K}[(f_{c_n})_{n=1}^{\infty}]$.
\end{prop}

\begin{proof} (cf. Proof of Proposition \ref{general}) Fix $z \in \overline{D}\left(0,\frac{1}{2} \right)$. Note that
$$|f_{c_1}(z)|=|z^2+c_1|\leq |z|^2+|c_1|\leq \left(\frac{1}{2} \right)^2+\frac{1}{4}=\frac{1}{2}.$$
Inductively we can prove that 
$|(f_{c_n} \circ \ldots \circ f_{c_1})(z)|\leq \frac{1}{2}$ for all integers $n\geq 1$.
\end{proof}

The following result is known in much more general settings (see \cite[Theorem 2.1]{N. Sibony} or \cite[Section 4]{KK18}). Our case is really elementary and we include the proof to make the paper more self-contained.

\begin{prop}
\label{compcn}
$\mathcal{K}[(f_{c_n})_{n=1}^{\infty}]$ is compact for a fixed sequence $(c_n)_{n=1}^{\infty} \subset \overline{D}\left(0,\frac{1}{4} \right)$.
\end{prop}

\begin{proof}
Fix $(c_n)_{n=1}^{\infty} \subset \overline{D}\left(0,\frac{1}{4} \right)$. We prove first that for every integer $n\geq 1$ we have
$$|z|\geq 3 \quad \Longrightarrow \quad |f_{c_n}(z)|>2|z|.$$
Fix $z \in \mathbb{C} \setminus D(0,3)$ and $n\geq 1$. Then
$$|f_{c_n}(z)|=|z^2+c_n|\geq |z|^2-|c_n|=|z|\left(|z|-\frac{|c_n|}{|z|}\right)>2|z|.$$

Consequently $\mathlarger{\mathcal{K}[(f_{c_n})_{n=1}^{\infty}]=\bigcap_{n=1}^{\infty} (f_{c_n} \circ \ldots \circ f_{c_1})^{-1}\left(\overline{D}(0,3) \right)}$ in view of Remark \ref{fJs}. It follows that $\mathcal{K}[(f_{c_n})_{n=1}^{\infty}]$ is compact.
\end{proof}

In what follows let us denote $F_n=f_{c_{n}}\circ f_{c_{n-1}} \circ \ldots \circ f_{c_2} \circ f_{c_1}$ for a fixed sequence $(c_n)_{n=1}^{\infty} \subset \mathbb{C}$. We also put $F_0:=\operatorname{id}_{\mathbb C}$. In the following classification, we use the notion of
the Julia set in the sense of \cite{Buger}, based on
the non-normality of the family $(F_n)_{n=1}^\infty$,
rather than on the boundary of the filled Julia set.

\begin{df}\textup{(cf. \cite[Definition 1]{Buger})}
We say that a sequence $(c_n)_{n=1}^{\infty}$ belongs to
\begin{itemize}
\item{class $\mathcal{P}_{I}$, if there is an invariant domain $M$, $\infty \in M$, such that $F_n \xrightarrow{n \to \infty} \infty$ locally uniformly in $M$,}
\item{class $\mathcal{P}_{II}$, if $F_n \xrightarrow{n \to \infty} \infty$ locally uniformly in some neighbourhood of
$\infty$, although there is no invariant domain $M$ such that $\infty \in M$,}
\item{class $\mathcal{P}_{III}$, if $\infty \in \mathcal{J}[(f_{c_{n}})_{n=1}^{\infty}]$.}
\end{itemize}
\end{df}

Note that it is possible to classify a sequence $(c_n)_{n=1}^{\infty}$ according to its growth.

\begin{thm}\textup{(cf. \cite[Theorem 1]{Buger})}
A sequence $(c_n)_{n=1}^{\infty}$ belongs to
\begin{itemize}
\item{class $\mathcal{P}_{I}$ if and only if $(c_n)_{n=1}^{\infty}$ is bounded,}
\item{class $\mathcal{P}_{II}$ if and only if $(c_n)_{n=1}^{\infty}$ is not bounded, but $\log^{+}{|c_n|}=O(2^n)$,}
\item{class $\mathcal{P}_{III}$ if and only if $\limsup_{n \to \infty}\frac{\log^{+}{|c_n|}}{2^n}=+\infty$.}
\end{itemize}

\end{thm}

In the rest of the chapter we will mainly deal with facts about the "size" of certain sets. The useful notion here is the diameter of a domain, i.e. $$\operatorname{diam}(A):=\sup\{|z-w|:\ z,w\in A\}.$$ Let us firstly describe the maximal range of the diameter of a stable domain.

\begin{thm}\textup{(cf. \cite[Theorem 5 \& 9]{Buger})}
1. Let $(c_n)_{n=1}^{\infty} \in \mathcal{P}_{I} \cup \mathcal{P}_{II}$ and $V \neq A(\infty)$ be a stable domain. Then
$$\operatorname{diam}(V)<4.$$
2. For every positive $d < 4$ there is a sequence $(c_n)_{n=1}^{\infty} \in \mathcal{P}_{I} \cup \mathcal{P}_{II}$ whose Fatou set has
a stable domain $V\neq A(\infty)$ such that
$$\operatorname{diam}(V)\geq d.$$
\end{thm}

In particular, the above theorem gives an upper bound on the diameter of the filled Julia set if its interior is the only bounded stable domain. This result, together with Proposition \ref{disconehalf}, yields

\begin{rmk}
For every sequence $(c_n)_{n=1}^{\infty} \subset \overline{D}\left(0,\frac{1}{4} \right)$ we have
$$1 \leq \operatorname{diam}\left(V_{{(c_n)}_{n=1}^{\infty}}\right)<4,$$
where $V_{{(c_n)}_{n=1}^{\infty}}$ is the stable domain containing 0.
\end{rmk}

Now we find a disc contained in a non-autonomous filled Julia set in a special case, which gives a lower bound on the diameter of this set. However, we need to make little modifications to Lemma 2.4 from \textup{\cite{D. Dumitru}} beforehand.

\begin{lemma}
\label{lem1}
Let $n\geq 2$. For any $a\in (0,1]$ define $P^{a}:[0,1] \longrightarrow \mathbb{R}$ by the formula $P^{a}(x):=x(x+2a)^{2n}-1$. Then
\begin{enumerate}
\item{$P^{a}$ is strictly increasing and thus injective;}
\item{There exists a unique $r_{a} \in (0,1)$ such that $P^{a}(r_{a})=0$;}
\item{Given $a_1,a_2 \in (0,1]$, we have
$$a_1\leq a_2 \Longrightarrow r_{a_1} \geq r_{a_2}.$$}
\end{enumerate}
\end{lemma}

\begin{proof}
{\it 1.} We have $(P^{a})'(x)=(x+2a)^{2n}+2xn(x+2a)^{2n-1}>0$ for $x\in [0,1]$. Therefore $P^{a}$ is strictly increasing on the interval $[0,1]$. It follows that $P^{a}$ is injective there.

{\it 2.} We have $P^{a}(0)=-1<0$ and $P^{a}(1)=(1+2a)^{2n}-1>0$. Hence in view of the intermediate value theorem there exists a point $r_{a} \in (0,1)$ such that $P^{a}(r_{a})=0$. It is unique, since $P^{a}$ is injective. In particular $r_{a}(r_{a}+2a)^{2n}=1$.

{\it 3.} Fix $a_1,a_2 \in (0,1]$ such that $a_1\leq a_2$. Then by the definition of $P^{a}$ we have $P^{a_1}(x)\leq P^{a_2}(x)$ for every $x \in [0,1]$. Since $P^{a_1}$ and $P^{a_2}$ are strictly increasing, $(P^{a_1})^{-1}(y)\geq (P^{a_2})^{-1}(y)$ for every $y \in [-1,P^{a_1}(1)]$. In particular, since $P^{a_1}(1)>0$, we obtain $r_{a_1}=(P^{a_1})^{-1}(0) \geq (P^{a_2})^{-1}(0)=r_{a_2}$.
\end{proof}

Recall now another result from \cite{D. Dumitru}.

\begin{prop}\textup{\cite[Proposition 2.6]{D. Dumitru}}
\label{prop1}
$\overline{D}(-1,r_n)\subset \mathcal{K}[z \mapsto z^{2n}-1]$ where $r_n \in ~ (0,1)$ is such that $r_n(r_n+2)^{2n}=1$ for every $n\geq 2$.
\end{prop}

Let us define $p_{k}(z):=z^{2n}-a^{(2n)^k}$ for $a \in (0,1]$ and integers $n \geq 2$ and $k\geq 0$. We give some generalisation of Proposition \ref{prop1}.

\begin{prop}
Fix $a\in (0,1]$ and $n\geq 2$. Then $\overline{D}(-\sqrt[2n]{a},r)\subset \mathcal{K}[(p_{k}^{\circ 2})_{k=0}^{\infty}]$, where $r \in (0,1)$ is such that $r(r+2\sqrt[2n]{a})^{2n}=1$.
\end{prop}

\begin{proof}
Fix $a\in (0,1]$ and $n\geq 2$. Recall that $p_{0}(z)=z^{2n}-a$. Then $p_{0}^{\circ 2}(z)=(z^{2n}-a)^{2n}-a$.\\

Fix $z \in \overline{D}(-\sqrt[2n]{a},r_{\sqrt[2n]{a}})$, where $r_{\sqrt[2n]{a}} \in (0,1)$ is such that $$r_{\sqrt[2n]{a}}(r_{\sqrt[2n]{a}}+2\sqrt[2n]{a})^{2n}=1$$ (the existence of $r_{\sqrt[2n]{a}}$ is assured by Lemma \ref{lem1}). Then $|z-w|\leq r_{\sqrt[2n]{a}}+2\sqrt[2n]{a}$ for every $w\in \{w_1,\ldots,w_{2n-1}\}$ where $\{w_1,\ldots,w_{2n-1}\}$ is the set of the roots of the equation $z^{2n}=a$ different from $-\sqrt[2n]{a}$.\\

Therefore
\begin{align*}
|p_{0}^{\circ 2}(z)+a| &=\big|(z^{2n}-a)^{2n}-a+a \big|=\big| (z^{2n}-a)^{2n} \big|=\\
&=\left|z+\sqrt[2n]{a} \right|^{2n}\cdot \prod_{i=1}^{2n-1} |z-w_i|^{2n}\leq r_{\sqrt[2n]{a}}^{2n}(r_{\sqrt[2n]{a}}+2\sqrt[2n]{a})^{(2n-1)2n}=\\
&=r_{\sqrt[2n]{a}}\left[r_{\sqrt[2n]{a}}(r_{\sqrt[2n]{a}}+2\sqrt[2n]{a})^{2n}\right]^{2n-1}=r_{\sqrt[2n]{a}}.
\end{align*}
We have proved that $p_{0}^{\circ 2}(z) \in \overline{D}(-a,r_{\sqrt[2n]{a}}).$\\

Take $r_{a} \in (0,1)$ such that $r_{a}(r_{a}+2a)^{2n}=1$. Then since $a\leq \sqrt[2n]{a}$, by Lemma \ref{lem1} we obtain $r_{a}\geq r_{\sqrt[2n]{a}}$. Hence $\overline{D}(-a,r_{\sqrt[2n]{a}}) \subset \overline{D}(-a,r_{a})$. Therefore we have $p_{0}^{\circ 2}(z) \in \overline{D}(-a,r_{a})$.\\

Now we consider $p_{1}(z)=z^{2n}-a^{2n}$. Repeating the same reasoning, we will show that $p^{\circ 2}_{1}(p^{\circ 2}_{0}(z)) \in \overline{D}(-a^{2n},r_{a})$.\\

Note that $p_{1}^{\circ 2}(z)=(z^{2n}-a^{2n})^{2n}-a^{2n}$. Therefore
\begin{align*}
|p_{1}^{\circ 2}(p_{0}^{\circ 2}(z))+a^{2n}| &=\big|((p_{0}^{\circ 2} (z))^{2n}-a^{2n})^{2n}-a^{2n}+a^{2n} \big|=\big| ((p_{0}^{\circ 2} (z))^{2n}-a^{2n})^{2n} \big|=\\
&=|p_{0}^{\circ 2}(z)+a|^{2n}\cdot \prod_{i=1}^{2n-1} |p_{0}^{\circ 2}(z)-\widetilde{w}_i|^{2n}\leq r_{a},
\end{align*}
where $\{\widetilde{w}_1,\ldots,\widetilde{w}_{2n-1}\}$ is the set of the roots of the equation $\zeta^{2n}=a^{2n}$ different from $-a$.\\

Inductively we can prove that
$$\forall k\geq 0 \ \exists r_{a^{(2n)^{k-1}}} \in (0,1): \ (p^{\circ 2}_{k} \circ p_{k-1}^{\circ 2} \circ \ldots \circ p_{0}^{\circ 2})(z) \in \overline{D}(-a^{(2n)^{k}},r_{a^{(2n)^{k-1}}}).$$
But since $a \in (0,1]$, we have $\overline{D}(-a^{(2n)^{k}},r_{a^{(2n)^{k-1}}}) \subset \overline{D}(0,3)$ for every integer $k\geq 1$.
\end{proof}

We already know that $\mathcal{K}[(p_{k}^{\circ 2})_{k=0}^{\infty}]$ is infinite. However, we can say more about it. 
\begin{prop}
\label{comp}
$\mathcal{K}[(p_{k}^{\circ 2})_{k=0}^{\infty}]$ is compact.
\end{prop}

\begin{proof}
Fix $a\in (0,1]$ and integer $n\geq 2$. Firstly we prove that for every integer $k\geq 0$ the following implication holds $$|z| \geq 2 \quad \Longrightarrow \quad |p_k(z)|> 7|z|.$$
Fix $z \in \mathbb{C}\setminus D(0,2)$ and $k\geq 0$. Then
$$|p_k(z)|=\left|z^{2n}-a^{(2n)^k} \right|\geq |z|^{2n}-a^{(2n)^k}=|z| \left(|z|^{2n-1}-\frac{a^{(2n)^k}}{|z|} \right)>7|z|.$$
Consequently $|p_k^{\circ 2}(z)|>7|p_{k}(z)|>49|z|$. In view of Remark \ref{fJs}
$$\mathcal{K}[(p_k^{\circ 2})_{k=0}^{\infty}]=\bigcap_{k=0}^{\infty}\left(p_k^{\circ 2} \circ \ldots \circ p_0^{\circ 2} \right)^{-1}(\overline{D}(0,2)).$$
It follows that $\mathcal{K}[(p_k^{\circ 2})_{k=0}^{\infty}]$ is compact.
\end{proof}

To conclude this section let us recall that in \cite{BB03} non-autonomous Julia sets associated with some special sequences of polynomials are considered. The authors define namely a class $\mathcal{B}$ of sequences $(f_n)_{n=1}^{\infty}$, where $f_n$ is a polynomial of degree $d_n \geq 2$   such that there is some $R>0$ with $$f_{n}(\{z \in \mathbb{C}:\ |z|\geq R \})\subset \{z \in \mathbb{C}:\ |z|>R \}$$ for all $n\geq 1 $ and $(f_n \circ \ldots \circ f_1)|_{\{z \in \mathbb{C}:\ |z|>R \}} \xrightarrow{n \to \infty} \infty$ locally uniformly.

\begin{ex}
$$(p_{k}^{\circ 2})_{k=0}^{\infty}\in \mathcal{B}.$$
\end{ex}

\begin{proof}
It is a direct consequence of the implication
$$\forall k\geq 0:\quad |z|\geq 2 \quad \Longrightarrow \quad |p_k^{\circ 2}(z)|>49|z|$$
from the proof of Proposition \ref{comp}.
\end{proof}

\begin{ex}
Fix a sequence $(c_n)_{n=1}^{\infty} \subset \overline{D}\left(0,\frac{1}{4} \right)$. Then $(f_{c_n})_{n=1}^{\infty} \in \mathcal{B}$.
\end{ex}

\begin{proof}
It is a direct consequence of the implication
$$\forall n \geq 1:\quad |z|\geq 3 \quad \Longrightarrow \quad |f_{c_n}(z)|>2|z|$$
from the proof of Proposition \ref{compcn}.
\end{proof}

Therefore, for both of these sequences we can apply a range of results collected in \cite{BB03}.

\section{H\"older Continuity Property of non-autonomous Julia sets}

In this section we are interested in potential-theoretic properties of non-autonomous filled Julia sets.\\

Denote by $\mathcal{SH}(U)$ the set of all subharmonic functions in an open subset $U\subset \mathbb{C}$. Consider the family
$$\mathcal{L}:=\{u\in \mathcal{SH}(\mathbb{C}) |\ \exists \beta \in \mathbb{R}:\ u(z)\leq \beta+\log ^{+} |z| \quad \textrm{for}\ z\in \mathbb{C} \}.$$
Recall that for a compact subset $E\subset \mathbb{C}$ the function
$$V_{E}(z):=\sup\{u(z):\ u\in \mathcal{L} \ \textrm{and}\ u|_{E}\leq 0\},\quad z\in \mathbb{C},$$ is called the \textit{L-extremal function} corresponding to $E$. A compact set $E$ is said to be \textit{regular} if $V_E$ is continuous. One can prove that if $E \subset \mathbb{C}$ is a non-polar compact set, then $V_{E}|_{\mathbb{C}\setminus \widehat{E}}$ coincides with the generalised complex Green function for $\mathbb{C} \setminus \widehat{E}$ with pole at infinity (cf. \cite[p. 182]{M. Klimek}).\\

The set
$$\widehat{E}:=\{z \in \mathbb{C}|\ \forall p \in \mathcal{P}(\mathbb{C}):\quad |p(z)|\leq \|p\|_{E}\},$$
where $\mathcal{P}(\mathbb{C})$ denotes the space of polynomials, is called the \textit{polynomial hull} of the set $E\subset \mathbb{C}$. A set $E$ is called \textit{polynomially convex}, if $E=\widehat{E}$.\\

The following properties follow directly from the definition of the $L$-extremal function.

\begin{prop}\textup{\cite[2.4, 2.18, 4.14]{J. Siciak}}
\label{wlex1}
\begin{enumerate}
\item{If $A,B\subset \mathbb C$ are compact sets, then $$A \subset B \ \Longrightarrow \ V_A \geq V_B.$$}
\item{If $E\subset \mathbb{C}$ is a compact set, then
$$V_E(z)=0 \ \Longleftrightarrow \ z\in \widehat{E}.$$}
\item{If $E \subset \mathbb{C}$ is a compact set, then $V_{E} \equiv V_{\widehat{E}}$.}
\end{enumerate}
\end{prop}

We recall a result proved in \cite{N. Sibony}, which we state in
a slightly different form.

\begin{thm}\textup{(cf. \cite[Theorem 2.1]{N. Sibony}, \cite[Proposition 3]{A. Zdunik})}
Let $(c_n)_{n=1}^{\infty} \subset \mathbb{C}$ be a bounded sequence. Then the function
$$g_{(c_n)_{n=1}^{\infty}}: \mathbb{C}\setminus \mathcal{K}[(f_{c_n})_{n=1}^{\infty}] \ni z \longmapsto \lim_{n \to \infty} \frac{1}{2^n} \log{|F_n(z)|} \in \mathbb{R}$$
is the complex Green function for $\mathbb{C}\setminus \mathcal{K}[(f_{c_n})_{n=1}^{\infty}]$ with pole at infinity. Putting $g_{(c_n)_{n=1}^{\infty}}|_{\mathcal{K}[(f_{c_n})_{n=1}^{\infty}]} \equiv 0$, the mapping $g_{(c_n)_{n=1}^{\infty}}$ extends continuously to $\mathbb{C}$.
\end{thm}

Let us further note that the following occurs.
\begin{prop}\textup{\cite[Corollary 4]{A. Zdunik}}
\label{wlex}
Fix a bounded sequence $(c_n)_{n=1}^{\infty} \subset \mathbb{C}$. Then 
$$\forall z \in \mathbb{C}:\quad V_{\mathcal{K}[(f_{c_n})_{n=2}^{\infty}]}(f_{c_1}(z))=2V_{\mathcal{K}[(f_{c_n})_{n=1}^{\infty}]}(z).$$
\end{prop}

\begin{proof}
This follows directly from the formula defining the Green function $g_{(c_n)_{n=1}^{\infty}}$.
\end{proof}
Recall the following definition.

\begin{df}
\label{HCP}
We say that a non-empty compact set $E\subset \mathbb{C}$ satisfies \textit{HCP} (\textit{H{\"o}lder Continuity Property}) if
$$\exists M>0\ \exists \alpha >0 \ \forall z\in \mathbb{C}:\quad \operatorname{dist}(z,E)\leq 1 \quad \Longrightarrow \quad  V_E(z)\leq M \operatorname{dist}(z,E)^{\alpha}.$$
\end{df}

Błocki showed that HCP implies the H{\"o}lder continuity of the Green function in the whole $\mathbb{C}$ (see \cite[Proposition 3.5]{J. Siciak3}). Recall that Sibony proved that $\mathcal{K}[p]$ has HCP for any polynomial $p$ of degree at least two (see \cite[Theorem VIII.3.2 and the comment after the proof]{CG}).\\

We will also use

\begin{ex}\textup{(cf. \cite[Example 5.1.1]{M. Klimek})}
\label{prz}
Fix $a \in \mathbb{C}$ and $r>0$. Then
$$\forall z\in \mathbb{C}:\quad V_{\overline{D}(a,r)}(z)=\log^{+} \frac{|z-a|}{r}.$$
\end{ex}

We need one new auxiliary tool. Let us denote $D(0,r):=\{z\in \mathbb{C}:\ |z|<r\}$ for $r>0$.

\begin{lemma}
\label{ogr}
If a sequence $(c_n)_{n=1}^{\infty} \subset \mathbb{C}$ is bounded, then
$$\exists \varrho>0 \ \forall z\in \mathcal{K}[(f_{c_n})_{n=1}^{\infty}]\ \forall j \geq 1:\ |F_j(z)|<\varrho.$$
\end{lemma}

\begin{proof}
Let $C>0$ be such that $|c_n|\leq C$ for every $n\geq 1$. Note that for every $n\geq 1$ and $z\in \mathbb{C} \setminus {D}(0,C+2)$ we have
\begin{equation}
\label{esc}
|f_{c_n}(z)|=|z^2+c_n|\geq |z|^2-|c_n|=|z|\left(|z|-\frac{|c_n|}{|z|}\right)\geq |z|\left(|z|-\frac{C}{|z|} \right)\geq 2|z|.
\end{equation}
It suffices therefore to take $\varrho:=C+2$, since in view of (\ref{esc}) if $|F_{j}(z)|\geq \varrho$ for some $j\geq 1$, then $|F_{n}(z)| \xrightarrow{n \to \infty} \infty$, hence $z\notin \mathcal{K}[(f_{c_n})_{n=1}^{\infty}]$.
\end{proof}

The proof of the following theorem is based on the proof of \cite[Theorem 1.2]{M. Kosek}.

\begin{thm}
\label{mainthm}
Let $(c_n)_{n=1}^{\infty} \subset \overline{D}\left(0,\frac{1}{4} \right)$. Then the set $\mathcal{K}[(f_{c_n})_{n=1}^{\infty}]$ has HCP.
\end{thm}

\begin{proof}
In view of Proposition \ref{compcn} the set $\mathcal{K}[(f_{c_n})_{n=1}^{\infty}]$ is compact. Thus we can fix an $r>1$ such that $\mathcal{K}[(f_{c_n})_{n=1}^{\infty}]\subset D(0,r)$.

Let $\varrho$ be a radius from Lemma \ref{ogr}. We define
$$R:=\max \{r,\varrho\}, \quad \alpha:=\log_{4R} 2,\quad M:=\log^{+}\left(8R^2+\frac{1}{2} \right).$$

For $z \in \mathcal{K}[(f_{c_{n}})_{n=1}^{\infty}]$ the inequality is obvious. Now, let $z \notin \mathcal{K}[(f_{c_{n}})_{n=1}^{\infty}]$ with $|z |< 2R$. Since $\mathcal{K}[(f_{c_n})_{n=1}^{\infty}]$ is compact, there exists $z_0 \in \mathcal{K}[(f_{c_n})_{n=1}^{\infty}]$ such that $|z-z_0|=\mathrm{dist} \left(z,\mathcal{K}[(f_{c_n})_{n=1}^{\infty}] \right)>0$.

Now, we consider a sequence of sets defined recursively:
$$K_0:=[z_0,z],\quad K_{j}:=F_j(K_0) \quad \textrm{for}\ j \in \mathbb{N}^{\star}.$$
Since $z \notin \mathcal{K}[(f_{c_n})_{n=1}^{\infty}]$, we have $F_{m_0}(z) \notin \overline{D}(0,2R)$ for some $m_0 \in \mathbb{N}^{\star}$.
Let $m:= \min \{n \in \mathbb{N}^{\star}:\ K_n \not \subset \overline{D}\left(0, 2R \right) \}$. Then there exists $z_1 \in [z_0,z] \setminus \{z_0\}$  such that $|F_m(z_1)| >2R$.

Let $w \in K_0$. By the definition of $m$ we conclude that
\begin{align*}
|(F_m)'(w)| &=|(f_{c_m}' \circ f_{c_{m-1}} \circ \ldots \circ f_{c_1})(w) \cdot (f'_{c_{m-1}} \circ f_{c_{m-2}} \circ \ldots \circ f_{c_1})(w) \cdot \ldots \cdot f_{c_1}'(w) |\leq \\
&\leq \left(\max \{|f_{c_j}'(z)|:\ |z| \leq 2R,\  j\in \{1,\ldots,m \} \}\right)^m=(4R)^m.
\end{align*}
Hence, in view of the Mean Value Theorem for $[z_0,z_1]$ we get $|F_m(z_0)-F_m(z_1)| \leq (4R)^m |z_0-z_1|$. Therefore by the choice of $z_0$ and $z_1$ we obtain
\begin{align*}
2R &< |F_m(z_1) | \leq (4R)^m |z_0-z_1| + |F_m(z_0)| \leq (4R)^m\textrm{dist}(z,\mathcal{K}[(f_{c_n})_{n=1}^{\infty}])+R
\end{align*}
and consequently $(4R)^m\textrm{dist}(z,\mathcal{K}[(f_{c_n})_{n=1}^{\infty}])>1$. Then by the choice of $\alpha$
\begin{equation}
\label{1}
\textrm{dist}(z,\mathcal{K}[(f_{c_n})_{n=1}^{\infty}])^{\alpha}>\left(\left((4R)^m \right)^{\alpha} \right)^{-1}=(2^m)^{-1}.
\end{equation}
Now, using Proposition \ref{wlex} repeatedly, we get
\begin{align}
\label{2}
V_{\mathcal{K}[(f_{c_n})_{n=1}^{\infty}]}(z)=\frac{1}{2^m}V_{\mathcal{K}[(f_{c_n})_{n=m+1}^{\infty}]}(F_{m}(z)).
\end{align}
By the definition of $m$ we have $|F_{m-1}(z)|\leq 2R$. And since $\overline{D}\left(0,\frac{1}{2}\right) \subset \mathcal{K}[(f_{c_n})_{n=m+1}^{\infty}]$ by Proposition \ref{disconehalf}, Proposition \ref{wlex1} and Example \ref{prz} yield
\begin{align}
\label{3} \nonumber
V_{\mathcal{K}[(f_{c_n})_{n=m+1}^{\infty}]}(F_{m}(z)) & \leq \sup \{V_{\mathcal{K}[(f_{c_n})_{n=m+1}^{\infty}]}\left(f_{c_m}(w)\right):\ |w|\leq 2R \}=\\ \nonumber
&=\sup \{V_{\mathcal{K}[(f_{c_n})_{n=m+1}^{\infty}]}\left(w^2+c_m \right):\ |w|\leq 2R \} \leq \\   \nonumber
& \leq \sup \bigg \{V_{\mathcal{K}[(f_{c_n})_{n=m+1}^{\infty}]}(v):\ |v|\leq 4R^2+\frac{1}{4} \bigg \} \leq \\   
& \leq \sup \bigg \{V_{\overline{D}\left(0,\frac{1}{2} \right)}(v):\ |v|\leq 4R^2+\frac{1}{4} \bigg \}=\\  \nonumber
&= \sup \bigg \{\log^{+}{\frac{|v|}{\frac{1}{2}}}:\ |v|\leq 4R^2+\frac{1}{4} \bigg \}= \\  \nonumber
&= \log^{+}\left(8R^2+\frac{1}{2} \right)=M.  \nonumber
\end{align}
Combining (\ref{1}), (\ref{2}), (\ref{3}) and the definition of $M$ yields
$$V_{\mathcal{K}[(f_{c_n})_{n=1}^{\infty}]}(z)\leq M\textrm{dist}(z,\mathcal{K}[(f_{c_n})_{n=1}^{\infty}])^{\alpha}.$$
Moreover, if $\textrm{dist}(z,\mathcal{K}[(f_{c_n})_{n=1}^{\infty}])\leq 1$, then
$$|z|\leq \textrm{dist}(z,\mathcal{K}[(f_{c_n})_{n=1}^{\infty}])+|z_0| \leq 1+R< 2R$$
and this completes the proof of our assertion.
\end{proof}

It is well-known that the H{\"o}lder Continuity Property (Definition \ref{HCP}) is sufficient for a compact set to preserve Markov's inequality (cf. \cite[Remark after Lemma 1]{J. Siciak2} and \cite{Markov}). Hence under the assumptions of the previous theorem the set $\mathcal{K}[(f_{c_n})_{n=1}^{\infty}]$ satisfies this inequality.

\subsection*{Acknowledgements}

I would like to thank Marta Kosek for constructive suggestions and Phil Rippon for helpful comments which helped me to improve the paper. I am also grateful to the anonymous referee for giving me some new ideas which have enriched my work.

\subsection*{Disclosure statement}

The author reports there are no competing interests to declare.

\noindent
Przemysław Sprus\\
\noindent
Doctoral School of Exact and Natural Sciences \hfill \& \hfill Institute of Mathematics\\
Jagiellonian University \hfill Faculty of Mathematics\\
Łojasiewicza 11 \hfill and Computer Science \\
30-348 Kraków, Poland \hfill Jagiellonian University\\
\hspace*{0pt}\hfill Łojasiewicza 6\\
\hspace*{0pt}\hfill 30-348 Kraków, Poland\\
\noindent
E-mail: \href{mailto:p.sprus@doctoral.uj.edu.pl}{p.sprus@doctoral.uj.edu.pl}

\begin{thebibliography}{9}

\bibitem{A. F. Beardon}
\text{A. F. Beardon, P. J. Rippon}, \textit{A remark on the shape of quadratic Julia sets}, Nonlinearity 7 (1994), 1277-1280.

\bibitem{BB03} R. Br\"uck,  M. B\"uger, {\it Generalized Iteration}, 
Comput. Methods Funct. Theory 3 (2003), 201-252.

\bibitem{Buger} M. B\"uger, {\it On the composition of polynomials of the form} $z^2+c_n$, Math. Ann. 310 (1998), no. 4, 661-683.

\bibitem{B97}  M. B\"uger, {\it Self-similarity of Julia sets of the 
composition of polynomials},  Ergodic Theory Dynam. Systems 17 (1997), 1289-1297.

\bibitem{CG} L. Carleson, T. W.  Gamelin,
{\it Complex Dynamics},
Universitext: Tracts in Mathematics, New York: Springer-Verlag, 1993.

\bibitem{D. Dumitru}
D. Dumitru, R. Ioan, \textit{Some remarks on filled-in Julia sets}, Analele Universităţii Oradea Fasc. Matematica 30(2) (2023), 19-24.

\bibitem{K. Falconer1}
K. J. Falconer, \textit{Fractal Geometry: Mathematical Foundations and Applications}, Second Edition, John Wiley \& Sons, 2003.

\bibitem{N. Sibony}
J. E. Fornaess and N. Sibony, \textit{Random iterations of rational functions}, Ergod. Th. \& Dynam. Sys. 11 (1991),
687-708.

\bibitem{KK18} M. Klimek, M. Kosek, {\it On the metric space of 
pluriregular sets}, Dolomites Res. Notes Approx. 11 (2018), 51-61.

\bibitem{M. Klimek}
M. Klimek, \textit{Pluripotential theory}, Oxford University Press, Oxford - New York - Tokyo, 1991.

\bibitem{M. Kosek}
M. Kosek, \textit{H{\"o}lder Continuity Property of filled-in Julia sets in $\mathbb{C}^n$}, Proc. Amer. Math. Soc. 125(7) (1997), 2029-2032.

\bibitem{A. Zdunik}
K. Lech, A. Zdunik, \textit{Total disconnectedness of Julia sets of random quadratic polynomials}, Ergod. Th. \& Dynam. Sys. 42 (2022), 1764-1780.

\bibitem{Markov} A. A. Markov, \textit{On a problem posed by D. I. Mendeleev} (in Russian), Izv. Akad. Nauk. St-Petersbourg 62 (1889), 1-24.

\bibitem{J. Siciak2} J. Siciak, \textit{Degree of convergence of some sequences in the conformal mapping theory}, Colloq. Math. 16 (1967), 49-59.

\bibitem{J. Siciak}
J. Siciak, \textit{Extremal plurisubharmonic functions in $\mathbb{C}^n$}, Ann. Polon. Math. 39 (1981), 175–211.

\bibitem{J. Siciak3}
J. Siciak, \textit{Wiener’s type sufficient conditions in $\mathbb{C}^n$}, Univ. Iagel. Acta Math. 35 (1997), 47–74.

\bibitem{T. Tao}
T. Tao, \textit{Holomorphic images of disks} (preprint), \url{https://terrytao.wordpress.com/tag/koebe-quarter-theorem/}



  
\end{thebibliography}
\end{document}